\documentclass[10pt, reqno]{amsart}

\usepackage{fullpage}
\usepackage{amssymb,amsmath,mathrsfs,amsthm}
\usepackage{amsfonts}
\usepackage{enumitem}
\usepackage{mathtools}
\usepackage{caption}
\usepackage{esint,comment}
\usepackage{graphicx}
\usepackage{xcolor, scalerel} 
\usepackage{hyperref}

\usepackage[T1]{fontenc}
\IfFileExists{mathdesign.sty}
  {\usepackage[bitstream-charter]{mathdesign}}
  {\usepackage{charter}}
\usepackage{eucal}

\usepackage{titlesec}

\usepackage[colorinlistoftodos]{todonotes}
\reversemarginpar
\setuptodonotes{
color = gray!10,
bordercolor = black,
linecolor = red,
textcolor = black,
}

\titleformat{\section}
{\normalfont\large\bfseries}
{\thesection}
{1em}
{}

\titleformat{\subsection}
{\normalfont\normalsize\bfseries}
{\thesubsection}
{1em}
{}

\titleformat{\subsubsection}
{\normalfont\normalsize\itshape}
{\thesubsubsection}
{1em}
{}

\makeatletter
\let\ams@original@appendix\appendix
\renewcommand{\appendix}{%
  \ams@original@appendix
  \titleformat{\section}
  {\normalfont\large\bfseries}
  {\appendixname~\thesection}
  {1em}
  {}%
}
\renewcommand{\@biblabel}[1]{[#1]\hfill}
\makeatother

\allowdisplaybreaks[4]

\newtheorem{lemma}{Lemma}
\newtheorem{corollary}{Corollary}
\newtheorem{remark}{Remark}
\newtheorem{theorem}{Theorem}

\newcommand{\N}{\mathbb{N}}
\newcommand{\R}{\mathbb{R}}

\newcommand{\bu}{\mathbf{u}}
\newcommand{\bb}{\mathbf{b}}
\newcommand{\bw}{\mathbf{w}}

\newcommand{\norm}[1]{{\left\Vert #1 \right\Vert}}
\newcommand{\set}[1]{{\left\lbrace #1 \right\rbrace}}

\newcommand{\ep}{\varepsilon}

\newcommand{\qand}{\quad \text{ and } \quad}

\DeclareMathOperator*{\divg}{div}

\DeclareMathOperator{\curl}{curl}

\newtheorem{problem}{Problem}[section]

\theoremstyle{plain}

\begin{document}

\title[Weighted rigidity for stationary Hall-MHD and magneto-micropolar flows]{Weighted integrability criteria for  stationary viscous flows}

\author[Y. Cho]{Youseung Cho}%
\address[Y. Cho]
{Department of Mathematics, Yonsei University, Seoul 03722, Republic of Korea}
\email{youseung@yonsei.ac.kr}

\author[H. In]{Hyunjin In}%
\address[H. In]
{Research Institute of Basic Sciences, Ajou University, Suwon 16499, Republic of Korea}
\email{hyunjinin@ajou.ac.kr}

\author[G. V-H]{Gast\'{o}n Vergara-Hermosilla}
\address[G. Vergara-Hermosilla]{School of Mathematics, Harbin Institute of Technology,  Harbin 150001,
Heilongjiang, China}
\email{gaston.v-h@outlook.com}

\keywords{Hall-magnetohydrodynamic equations, magneto-micropolar equations, rigidity, weighted integrability}
\subjclass[2020]{35Q35, 35B53, 76W05}

\maketitle

\begin{abstract}
We establish Liouville-type theorems for stationary viscous fluid systems in $\mathbb{R}^3$ under weighted integrability conditions. For the stationary Hall-magnetohydrodynamic equations, we prove that every smooth solution is trivial provided that the velocity and magnetic fields satisfy weighted $L^{9/2}$ integrability conditions involving two possibly different positive non-decreasing weight functions, subject to a compatibility condition between the weights. The proof relies on a local energy estimate and a selection argument along a common sequence of dyadic annuli. We also establish a Liouville-type criterion for the stationary magneto-micropolar equations, where the same weighted integrability assumptions on the velocity and magnetic fields are supplemented by an exponential growth condition on the microrotation field, with a sharp threshold within this criterion. As corollaries, we obtain Liouville-type results for the classical stationary magnetohydrodynamic and Navier--Stokes equations, recovering, in particular, the Chae--Wolf logarithmic integrability condition.
\end{abstract}

\section{Introduction and presentation of the results}
\label{S1}

Liouville-type theorems play a fundamental role in the analysis of stationary fluid equations. They address the question of whether a solution defined on the whole space must necessarily be trivial under suitable assumptions on its regularity, integrability, or behavior at infinity. For viscous fluid systems, this question is particularly delicate in the natural energy class, where the available a priori bounds do not always provide enough information to exclude nontrivial stationary solutions.

We begin with the stationary Navier--Stokes equations in $\mathbb{R}^3$,
\begin{equation}\label{SNS}
- \Delta \bu
+ (\bu \cdot \nabla) \bu
+ \nabla \pi
= 0,
\qquad
\divg \bu
= 0,
\end{equation}
where $\bu : \mathbb{R}^3 \to \mathbb{R}^3$ is the velocity field and
$\pi : \mathbb{R}^3 \to \mathbb{R}$ is the pressure.

A natural question is whether the zero solution is the only solution to \eqref{SNS} in the energy class
\[
\nabla \bu \in L^2(\mathbb{R}^3)
\]
under the additional assumption that the velocity vanishes at infinity. While the existence of solutions in this class is classical (see, for instance, \cite[Theorem 16.2]{lemarie2016navier}), uniqueness in three dimensions remains an open problem. In fact, this question was raised by Galdi \cite[Remark X.9.4 and Theorem X.9.5]{galdi2011introduction} and Seregin \cite{Ser2016}:

\begin{problem}\label{Conjecture1}
Let $(\bu, \pi)$ be a solution of \eqref{SNS} satisfying
\begin{equation}
\label{Conjecture}
\nabla \bu \in L^2(\mathbb{R}^3),
\qquad
\lim_{|x| \to \infty} \bu (x) = 0.
\end{equation}
Show that $\bu \equiv 0$.
\end{problem}

By the Sobolev embedding, \eqref{Conjecture} implies that $\bu \in L^6(\mathbb{R}^3)$.
Nevertheless, this information alone does not seem sufficient to settle Problem~\ref{Conjecture1}. A substantial part of the literature has therefore been devoted to finding additional assumptions that guarantee
the triviality of finite-energy solutions.
A fundamental result in this direction is due to Galdi \cite{galdi2011introduction}, who proved that
\[
\bu \in L^{9/2} (\mathbb{R}^3)
\]
is sufficient to conclude that $\bu \equiv 0$. This integrability
criterion was subsequently improved by Chae and Wolf \cite{CW16},
who showed that the same conclusion follows from the weaker condition
\[
\int_{\mathbb{R}^3}
|\bu (x)|^{9/2}
\bigl[\log(2 + | \bu (x)|^{-1})\bigr]^{-1}\,dx
<+\infty.
\]
In particular, their result shows that the global $L^{9/2}$-integrability assumption can be relaxed by introducing a
suitable weight that weakens the integrability requirement near the zero set of the velocity. Other approaches have considered conditions involving low-frequency components, critical spaces, estimates on $\Delta \bu$, or structural properties of the velocity; see, among others, \cite{Cha14,KTW17,Lerner26,Ser16,Sereginetwang,V2026}.
For further developments and references concerning Liouville-type theorems for the stationary Navier--Stokes equations, we refer to
Chapter 16 of \cite{lemarie2016navier}.\\ 

The logarithmic condition of Chae and Wolf suggests that the particular choice of the logarithmic weight is not essential. This observation motivates the weighted framework considered in the present work. 
In the recent work  \cite{FVH2026}, the authors studied Liouville-type criteria for the stationary Navier--Stokes equations under more general weighted integrability assumptions based on Chae and Wolf ideas. Here we develop this viewpoint further by
formulating conditions directly in terms of positive non-decreasing weight functions. The resulting criterion includes the Chae--Wolf condition and allows for a broader class of weights, thereby providing a flexible way of measuring the integrability required to force triviality.

More precisely, the purpose of this paper is to extend this weighted approach to stationary viscous systems involving magnetic fields and additional microrotational effects. We consider first   smooth solutions $(\bu, \bb, \pi)$ to the stationary Hall-magnetohydrodynamic equations in $\R^3$,
\begin{equation}
\label{H11}
\begin{split}
- \Delta \bu + (\bu \cdot \nabla) \bu - (\bb \cdot \nabla) \bb + \nabla \pi
&= 0, \\
- \Delta \bb + (\bu \cdot \nabla) \bb - (\bb \cdot \nabla) \bu
+ \curl \left((\curl \bb) \times \bb \right)
&= 0, \\
\divg \bu
= \divg \bb
&= 0.
\end{split}
\end{equation}
Here $\bu : \R^3 \to \R^3$ is the velocity, $\bb : \R^3 \to \R^3$ is the magnetic field, and $\pi : \R^3 \to \R$ is the total pressure. The same arguments apply to any fixed positive Hall coefficient, with constants that may depend on its value.
For this system, we establish a Liouville-type criterion in terms of two possibly different weights, one associated with the velocity and the other with the magnetic field. More precisely, let
$\omega_1,\omega_2:(0,\infty)\to(0,\infty)$ be non-decreasing
functions, and define
\[
\omega_*(t)
:=
\min\left\{
\omega_1(t),
\omega_1(t)^{1/3}\omega_2(t)^{2/3}
\right\},
\qquad t>0.
\]
The condition imposed on $\omega_*$ captures the interaction between
the two weights in the nonlinear estimates. In particular, we stress that weighted integrands are defined to be zero where the corresponding fields vanish; on the other hand, we remark that it is not necessary to require the corresponding divergence condition separately for both $\omega_1$ and $\omega_2$. Our first main result reads as follows.

\begin{theorem}
\label{TH}
Let $(\bu, \bb, \pi)$ be a smooth solution of \eqref{H11}.
If
\begin{equation}
\label{H12}
\int_0^1
\omega_* (t)
\frac{dt}{t}
= \infty
\end{equation}
and
\begin{equation}
\label{H13}
\int_{\R^3}
\left(
|\bu|^{9 / 2} \omega_1 (|\bu|)
+ |\bb|^{9 / 2} \omega_2 (|\bb|)
\right) dx
< \infty,
\end{equation}
then $\bu \equiv 0$ and $\bb \equiv 0$.
\end{theorem}

Note that the weighted integrability requirement can be distributed differently between the velocity and magnetic fields, while the compatibility condition on the weights is encoded in the single function $\omega_*$.\\

We next turn to the stationary magneto-micropolar equations. This system couples the velocity and magnetic fields with an additional unknown describing the local rotation of the fluid particles. More precisely, we consider smooth solutions $(\bu, \bb, \bw, \pi)$ to the stationary magneto-micropolar equations in $\R^3$,
\begin{equation}
\label{M11}
\begin{split}
- (\mu + \chi) \Delta \bu + (\bu \cdot \nabla) \bu - (\bb \cdot \nabla) \bb + \nabla \pi
- 2 \chi \curl \bw
&= 0, \\
- \nu \Delta \bb + (\bu \cdot \nabla) \bb - (\bb \cdot \nabla) \bu
&= 0, \\
- \gamma \Delta \bw 
+ (\bu \cdot \nabla) \bw
- \kappa \nabla \divg \bw 
- 2 \chi \curl \bu
+ 4 \chi \bw 
&= 0, \\
\divg \bu
= \divg \bb
&= 0.
\end{split}
\end{equation}
Here $\bu : \R^3 \to \R^3$ is the velocity, $\bb : \R^3 \to \R^3$ is the magnetic field, $\bw : \R^3 \to \R^3$ is the microrotation, and $\pi : \R^3 \to \R$ is the total pressure, which includes the magnetic pressure.
The coefficients $\mu, \chi, \nu, \gamma$ are positive constants and $\kappa \ge 0$.  
Micropolar fluid models were introduced by Eringen \cite{Eringen66} to describe fluids whose particles possess an internal microstructure and, consequently, additional rotational degrees of freedom.

For the mathematical theory of these fluids, we refer to the book by {\L}ukaszewicz \cite{Lukaszewicz99}.
The magneto-micropolar model incorporates the interaction with a magnetic field; see Ahmadi and Shahinpoor \cite{AS74}. 
The mathematical analysis of these systems has largely focused on their time-dependent formulations. In particular, Rojas-Medar \cite{RojasMedar97} established local existence and uniqueness of strong solutions, while Rojas-Medar and Boldrini \cite{RMB98} proved existence of weak solutions and uniqueness in two dimensions.

The stationary magneto-micropolar system has received attention more recently.
Kim and Ko \cite{KK24} established Liouville-type results under assumptions involving mean oscillations of suitable potentials, Lebesgue integrability, and decay at infinity.
Cho, Neustupa, and Yang \cite{CNY2025} proved that a smooth solution of \eqref{M11} satisfies $\bu \equiv 0$, $\bb \equiv 0$, and $\bw \equiv 0$ if $\bu, \bb \in L^{9 / 2} (\R^3)$ and $\bw \in L^q (\R^3)$ for some $1 \le q \le \infty$.
Zhang and Zu \cite{ZZ26} developed additional estimates and interpolation arguments to extend the ranges of admissible integrability exponents.

In our second main result, we impose the same weighted integrability condition on the velocity and magnetic fields using the same pair of weights $\omega_1,\omega_2$ as above.
For $R > 0$, let $B(R) = \set{x \in \R^3 : |x| < R}$.
For the microrotation field $\bw$, we impose an exponential growth bound on $\int_{B(R)} |\bw|^2 dx$ along a sequence of radii tending to infinity.
Our result reads as follows.

\begin{theorem}
\label{TM}
Let $(\bu, \bb, \bw, \pi)$ be a smooth solution of \eqref{M11}.
If
\begin{equation}
\label{M12b}
\int_0^1
\omega_* (t)
\frac{dt}{t}
= \infty,
\end{equation}
\begin{equation}
\label{M13}
\int_{\R^3}
\left(
|\bu|^{9 / 2} \omega_1 (|\bu|)
+ |\bb|^{9 / 2} \omega_2 (|\bb|)
\right) dx
< \infty,
\end{equation}
and
\begin{equation}
\label{M14}
\liminf_{R \to \infty}
\frac{1}{R}
\log \left(2 + \int_{B(R)} |\bw|^2 dx \right)
< 4 \sqrt{\frac{\chi}{\gamma + \kappa}},
\end{equation}
then $\bu \equiv 0$, $\bb \equiv 0$, and $\bw \equiv 0$.
\end{theorem}

Some remarks are in order.

\begin{remark}
Theorem \ref{TM} requires no weighted integrability condition on $\bw$.
Condition \eqref{M14} holds whenever $\int_{B(R)} |\bw|^2 dx$ has at most polynomial growth.
In particular, the condition $\int_{\set{|\bw| > 1}} |\bw|^3 dx < \infty$ implies \eqref{M14}, since
$\int_{B(R)} |\bw|^2 dx \le |B(R)| + \int_{\set{|\bw| > 1}} |\bw|^3 dx$.
It is therefore also sufficient to assume
$\int_{\R^3} |\bw|^{9 / 2} \omega_3 (|\bw|) dx < \infty$
for some non-decreasing function $\omega_3 : (0, \infty) \to (0, \infty)$, because $\int_{\set{|\bw| > 1}} |\bw|^3 dx \le \omega_3 (1)^{- 1} \int_{\R^3} |\bw|^{9 / 2} \omega_3 (|\bw|) dx$.
\end{remark}

\begin{remark}
The constant and the strict inequality in \eqref{M14} are sharp within this exponential growth criterion.
Indeed, take $\bu = \bb = 0$, $\pi = 0$, and $\bw(x) = (e^{2 \sqrt{\chi / (\gamma + \kappa)} x_1}, 0, 0)$.
Then 
\[
\curl \bw = 0
\qand
\Delta \bw 
= \nabla \divg \bw 
= 4 \chi \bw / (\gamma + \kappa).
\]
Thus, the third equation in \eqref{M11} reduces to zero, and the other equations hold as well.
The weights $\omega_1 = \omega_2 = 1$ satisfy \eqref{M12b}, and the integral in \eqref{M13} vanishes.
For $R > 2$, integration over the unit ball centered at $(R - 1, 0, 0)$ and the bound $x_1 < R$ on $B(R)$ give
\[
|B(1)| e^{4 (R - 2) \sqrt{\chi / (\gamma + \kappa)}}
\le \int_{B(R)} |\bw|^2 dx
\le |B(R)| e^{4 R \sqrt{\chi / (\gamma + \kappa)}}.
\]
Since $|B(R)| = R^3 |B(1)|$, this yields
\begin{align*}
\frac{\log |B(1)|}{R}
+ 4 \left(1 - \frac{2}{R}\right)
\sqrt{\frac{\chi}{\gamma + \kappa}} 
&\le \frac{1}{R}
\log \left(2 + \int_{B(R)} |\bw|^2 dx \right) \\
&\le \frac{\log (2 + |B(1)|) + 3 \log R}{R}
+ 4 \sqrt{\frac{\chi}{\gamma + \kappa}}.
\end{align*}
As $R \to \infty$, we obtain equality in \eqref{M14} with $\liminf$ replaced by $\lim$.
Since $\bw \not \equiv 0$, Theorem \ref{TM} fails if $<$ is replaced by $\le$ in \eqref{M14} or if the constant on the right-hand side is increased.
\end{remark}

\subsection*{Classical systems as corollaries}
 
The results established above also yield Liouville-type theorems for several classical stationary fluid systems as direct consequences of our main results. The systems \eqref{H11} and \eqref{M11} provide two examples of this broader applicability, despite their distinct coupling mechanisms.
In the Hall-MHD system \eqref{H11}, the Hall term introduces an additional nonlinear contribution involving derivatives of the magnetic field. In contrast, the magneto-micropolar system \eqref{M11} involves an additional microrotation field, which is coupled to the velocity through curl terms. Nevertheless, both systems can be treated within the same weighted integrability framework: the velocity and magnetic fields are subject to the weighted condition appearing in our main theorem, while the microrotation field is controlled through a separate growth assumption.\\

By suppressing the additional couplings and fields, the same result further yields Liouville-type criteria for the classical stationary fluid systems encompassed by \eqref{M11}. We formulate these consequences below.

\begin{corollary}
\label{C1}
Let $(\bu, \bb, \pi)$ be a smooth solution to the stationary magnetohydrodynamic equations in $\R^3$, obtained by omitting the Hall term in \eqref{H11}.
If \eqref{H12} and \eqref{H13} hold, then $\bu \equiv 0$ and $\bb \equiv 0$.
\end{corollary}

\begin{proof}
With the Hall term omitted, the proof of Lemma \ref{LH} gives \eqref{H21} without its last term.
The proof of Theorem \ref{TH} then applies.
\end{proof}

\begin{corollary}
\label{C2}
Let $(\bu, \pi)$ be a smooth solution to the stationary Navier--Stokes equations in $\R^3$ and let $\omega : (0, \infty) \to (0, \infty)$ be non-decreasing.
If
\[
\int_0^1 \omega (t) \frac{dt}{t} = \infty
\qand
\int_{\R^3} |\bu|^{9 / 2} \omega (|\bu|) dx < \infty,
\]
then $\bu \equiv 0$.
\end{corollary}

\begin{proof}
Apply Corollary \ref{C1} with $\bb = 0$ and $\omega_1 = \omega_2 = \omega$.
\end{proof}

\begin{remark}
For $\alpha, \beta \ge 0$, take $\omega_1 (t) = [\log (2 + t^{- 1})]^{- \alpha}$ and $\omega_2 (t) = [\log (2 + t^{- 1})]^{- \beta}$.
Then \eqref{H12} is equivalent to $\alpha \le 1$ and $\alpha + 2 \beta \le 3$.
In particular, $\alpha = \beta = 1$ recovers the logarithmic weights in \cite{CW16} and \cite[Theorem~1.2]{FW21}.
Moreover, the choice $\alpha = 0$ and $\beta = 3 / 2$ satisfies \eqref{H12}, although $\int_0^1 \omega_2 (t) dt / t < \infty$.
Likewise, the iterated logarithmic weight $\omega (t) = [\log (2 + t^{- 1}) \log \log (e^2 + t^{- 1})]^{- 1}$ is positive, non-decreasing on $(0, \infty)$, and satisfies $\int_0^1 \omega (t) dt / t = \infty$.
\end{remark}

\subsection*{Organization of the paper}

In Section \ref{S2} we establish the local energy estimate for the Hall-magnetohydrodynamic equations (Lemma \ref{LH}), which is the key tool in the proof of Theorem \ref{TH} given in Section \ref{S3}. Section  \ref{S5} is devoted to the magneto-micropolar system: we first derive the corresponding local energy estimate (Lemma \ref{LM}) and then prove a uniform local $L^2$ bound
 for the microrotation field (Lemma \ref{LW}), which is needed to control the additional coupling. The proof of Theorem \ref{TM} is completed in Section \ref{S6}.\\

Throughout the paper, for $r > 0$, we write
$S(r) = \set{x \in \R^3 : r / 2 \le |x| < r}$.
$C$ denotes a generic positive constant that may change from line to line.

\section{A local energy estimate for the Hall-magnetohydrodynamic equations}
\label{S2}

We use the following iteration lemma.

\begin{lemma}
[Lemma 8 of \cite{MR3720841}]
\label{L2}
Let $f(r)$ be a non-negative bounded function on $[R_0, R_1] \subset [0, \infty)$.
If there are non-negative constants $A$, $B$, $C$ and positive exponents $b < a$ and a parameter $\theta \in (0, 1)$ such that for all $R_0 \le r < R \le R_1$
\[
f(r) \le \theta f(R) + \frac{A}{(R - r)^a} + \frac{B}{(R - r)^b} + C,
\]
then for all $R_0 \le r < R \le R_1$
\[
f(r) \le C_{a, \theta} 
\left( \frac{A}{(R - r)^a} 
+ \frac{B}{(R - r)^b} 
+ C \right).
\]
\end{lemma}

The local energy estimate is the following.
Compared with the magnetohydrodynamic case, the only new term is the last one.

\begin{lemma}
\label{LH}
Let $(\bu, \bb, \pi)$ be a smooth solution to \eqref{H11}.
For every $R > 0$,
\begin{equation}
\label{H21}
\begin{split}
\int_{B(R / 2)}
\left(|\nabla \bu|^2 + |\nabla \bb|^2 \right) dx
&\le C R^{- 1}
\left(
\norm{\bu}_{L^3 (S(R))}^2
+ \norm{\bb}_{L^3 (S(R))}^2
\right) \\
&\quad + C R^{- 1}
\left(
\norm{\bu}_{L^3 (S(R))}^3
+ \norm{\bu}_{L^3 (S(R))}
\norm{\bb}_{L^3 (S(R))}^2
\right)
+ C R^{- 2} \norm{\bb}_{L^4 (S(R))}^4,
\end{split}
\end{equation}
where $C$ is independent of $R$.\end{lemma}

\begin{proof}
Fix $R > 0$ and $\sqrt{3} R / 2 \le r < s \le R$.
From \cite[(5.1)]{CNY2024}, we obtain
\begin{align*}
\int_{B(r)} \left(|\nabla \bu|^2 + |\nabla \bb|^2 \right) dx
&\le \frac{1}{2} \int_{B(s)} \left(|\nabla \bu|^2 + |\nabla \bb|^2 \right) dx
+ \frac{C R}{(s - r)^2}
\left(\norm{\bu}_{L^3 (S(R))}^2 + \norm{\bb}_{L^3 (S(R))}^2 \right) \\
&\quad + \frac{C}{s - r}
\left(\norm{\bu}_{L^3 (S(R))}^3
+ \norm{\bu}_{L^3 (S(R))} \norm{\bb}_{L^3 (S(R))}^2 \right)
+ \frac{C}{(s - r)^2} \norm{\bb}_{L^4 (S(R))}^4,
\end{align*}
where the Hall term can be estimated as follows: for every $\ep > 0$,
\[
\frac{C}{s - r}
\int_{B(s) \setminus B(r)} |\bb|^2 |\nabla \bb| dx
\le \ep \int_{B(s)} |\nabla \bb|^2 dx
+ \frac{C_\ep}{(s - r)^2} \norm{\bb}_{L^4 (S(R))}^4.
\]
Applying Lemma \ref{L2} gives \eqref{H21}.
\end{proof}

\section{Proof of Theorem \ref{TH}}
\label{S3}

To estimate the mixed term in \eqref{H21}, we need bounds for $\bu$ and $\bb$ on the same annuli.
For $n \ge 1$, define
\[
A_n
:= \int_{S(2^n)}
\left(
|\bu|^{9 / 2} \omega_1 (|\bu|)
+ |\bb|^{9 / 2} \omega_2 (|\bb|)
\right) dx.
\]

The constants below may depend on the finite integral in \eqref{H13} and the fixed weights, but are independent of $n$ and $j$.

\medskip
\noindent
\textbf{Step 1. Selection of a common sequence.}
Since the annuli $S(2^n)$ are pairwise disjoint, \eqref{H13} gives
\[
\sum_{n = 1}^{\infty} A_n
< \infty.
\]
The function $\omega_*$ is non-decreasing. 
Hence, for $N \ge 1$,
\[
\int_{2^{- (N + 1)}}^{1 / 2}
\omega_* (t)
\frac{dt}{t}
\le (\log 2) \sum_{n = 1}^N
\omega_* (2^{- n}).
\]
The integral over $[1 / 2, 1]$ is at most
$(\log 2) \omega_1 (1)$. By the monotone convergence theorem as $N \to \infty$, using
\eqref{H12}, we obtain
\begin{equation}
\label{H37}
\sum_{n = 1}^{\infty}
\omega_* (2^{- n})
= \infty.
\end{equation}

To estimate the quadratic terms and the Hall term in \eqref{H21}, we use a lower bound for each weight separately.
We restrict the sum in \eqref{H37} to the set
\begin{equation}
\label{H31a}
I :=
\set{
n \in \N :
\min \set{\omega_1 (2^{- n}), \omega_2 (2^{- n})}
\ge 2^{- n / 2}
}.
\end{equation}
The quantity $\omega_* (2^{- n})$ in \eqref{H37} is bounded by both
$\omega_1 (2^{- n})$ and
$\omega_1 (1)^{1 / 3} \omega_2 (2^{- n})^{2 / 3}$.
Splitting the excluded indices according to which weight is
smaller than $2^{- n / 2}$ therefore gives
\[
\sum_{n \notin I}
\omega_* (2^{- n})
\le \sum_{n = 1}^{\infty} 2^{- n / 2}
+ \omega_1 (1)^{1 / 3}
\sum_{n = 1}^{\infty} 2^{- n / 3}
< \infty.
\]
Thus, \eqref{H37} implies
\begin{equation}
\label{H38}
\sum_{n \in I}
\omega_* (2^{- n})
= \infty.
\end{equation}

Together with the summability of the annular integrals, this gives a strictly increasing sequence of $n_j$ satisfying \eqref{H31a} such that
\begin{equation}
\label{H36}
\lim_{j \to \infty}
\frac{A_{n_j}}{\omega_* (2^{- {n_j}})}
= 0.
\end{equation}
Indeed, otherwise the ratio in \eqref{H36}, with $n$ in place of $n_j$, would be bounded below by a positive constant for all sufficiently large $n \ge 1$ satisfying \eqref{H31a}.
Summing over these integers would contradict the summability of the annular integrals, since every tail of the series in \eqref{H38} diverges.

\medskip
\noindent
\textbf{Step 2. Annular norm estimates.}
Fix $n \ge 1$ satisfying \eqref{H31a}.
Splitting at $|\bu| = 2^{- n}$, using monotonicity of $\omega_1$
on the upper part, and applying H\"older's inequality, we obtain
\[
\int_{S(2^n)} |\bu|^3 dx
\le 2^{- 3 n} |S(2^n)|
+ |S(2^n)|^{1 / 3}
\left(
\frac{\int_{S(2^n)} |\bu|^{9 / 2} \omega_1 (|\bu|) dx}
{\omega_1 (2^{- n})}
\right)^{2 / 3}
\le C + C 2^n
\left(
\frac{A_n}
{\omega_1 (2^{- n})}
\right)^{2 / 3}.
\]
Here we used $|S(2^n)| \le C 2^{3 n}$.
Thus, applying the same argument to $\bb$ and $\omega_2$ yields
\begin{equation}
\label{H31}
\norm{\bu}_{L^3 (S(2^n))}
\le C + C 2^{n / 3}
\left(
\frac{A_n}
{\omega_1 (2^{- n})}
\right)^{2 / 9},
\qquad
\norm{\bb}_{L^3 (S(2^n))}
\le C + C 2^{n / 3}
\left(
\frac{A_n}
{\omega_2 (2^{- n})}
\right)^{2 / 9}.
\end{equation}
By \eqref{H13} and \eqref{H31a}, the sum of these norms is at most $C 2^{4 n / 9}$. 
Consequently,
\begin{equation}
\label{H32}
2^{- n}
\left(\norm{\bu}_{L^3 (S(2^n))}^2
+ \norm{\bb}_{L^3 (S(2^n))}^2 \right)
\le C 2^{- n / 9}.
\end{equation}

For the velocity cubic term, cube the first bound in
\eqref{H31} and use
$\omega_* (2^{- n}) \le \omega_1 (2^{- n})$ to obtain
\begin{equation}
\label{H33}
2^{- n} \norm{\bu}_{L^3 (S(2^n))}^3
\le C 2^{- n}
+ C
\left(
\frac{A_n}{\omega_* (2^{- n})}
\right)^{2 / 3}.
\end{equation}

For the mixed term, multiply the first bound in \eqref{H31} by the square of the second bound and by $2^{- n}$.
Apart from the product of the two weighted factors, the resulting terms are bounded by $C (2^{- n} + 2^{- 5 n / 9} + 2^{- n / 9})$ by \eqref{H13} and \eqref{H31a}.
For the remaining product, each annular integral is bounded by its sum, and the product of the denominators is
\[
\omega_1 (2^{- n})^{2 / 9} \omega_2 (2^{- n})^{4 / 9} 
= (\omega_1 (2^{- n})^{1 / 3} \omega_2 (2^{- n})^{2 / 3})^{2 / 3}.
\]
Thus,
\begin{equation}
\label{H34}
\begin{split}
2^{- n} \norm{\bu}_{L^3 (S(2^n))}
\norm{\bb}_{L^3 (S(2^n))}^2
&\le C 2^{- n / 9}
+ C
\left(
\frac{A_n}
{\omega_1 (2^{- n})}
\right)^{2 / 9}
\left(
\frac{A_n}
{\omega_2 (2^{- n})}
\right)^{4 / 9} \\
&\le C 2^{- n / 9}
+ C
\left(
\frac{A_n}{\omega_* (2^{- n})}
\right)^{2 / 3}.
\end{split}
\end{equation}

The Hall term requires an additional $L^4$ calculation.
By splitting at $|\bb| = 2^{-n}$ and applying H\"older’s inequality
\[
\int_{S(2^n)} |\bb|^4 dx
\le 2^{- 4 n} |S(2^n)|
+ |S(2^n)|^{1 / 9}
\left(\frac{A_n}{\omega_2 (2^{- n})} \right)^{8 / 9}
\le C 2^{- n} 
+ C 2^{n / 3}
\left(\frac{A_n}{\omega_2 (2^{- n})} \right)^{8 / 9}.
\]
Here monotonicity gives $\omega_2 (|\bb|) \ge \omega_2 (2^{- n})$ on the upper part.
By \eqref{H13} and \eqref{H31a},
$A_n / \omega_2 (2^{- n}) \le C 2^{n / 2}$.
Consequently,
\begin{equation}
\label{H310}
2^{- 2 n} \norm{\bb}_{L^4 (S(2^n))}^4
\le C 2^{- 3 n} + C 2^{- 11 n / 9}
\le C 2^{- n / 9}.
\end{equation}

\medskip
\noindent
\textbf{Step 3. Vanishing of the energy.}
Apply \eqref{H21} with $R = 2^n$ and insert \eqref{H32},
\eqref{H33}, \eqref{H34}, and \eqref{H310}. 
For $n \ge 1$ satisfying \eqref{H31a}, this gives
\begin{equation}
\label{H35}
\int_{B(2^{n - 1})}
\left(|\nabla \bu|^2 + |\nabla \bb|^2 \right) dx
\le C 2^{- n / 9}
+ C
\left(
\frac{A_n}{\omega_* (2^{- n})}
\right)^{2 / 3}.
\end{equation}
Set $n = n_j$ in \eqref{H35}. 
The right-hand side tends to zero by
\eqref{H36}. 
For any fixed $\rho > 0$, we have
$B(\rho) \subset B(2^{n_j - 1})$ for all sufficiently large $j$, and hence
\[
\int_{B(\rho)} (|\nabla \bu|^2 + |\nabla \bb|^2) dx
= 0.
\]
Since $\rho$ is arbitrary, $\bu$ and $\bb$ are constant on $\R^3$.
If either constant were nonzero, its weighted integrand in \eqref{H13} would be a positive constant on $\R^3$, contrary to \eqref{H13}.
Thus, $\bu \equiv 0$ and $\bb \equiv 0$.
\qed

\section{A local energy estimate for the magneto-micropolar equations}
\label{S5}

\begin{lemma}
\label{LM}
Let $(\bu, \bb, \bw, \pi)$ be a smooth solution to \eqref{M11}.
For every $R > 1$,
\begin{equation}
\label{M21}
\begin{split}
\int_{B(R / 2)}
\left(|\nabla \bu|^2 + |\nabla \bb|^2 + |\nabla \bw|^2 + |\bw|^2 \right) dx
&\le C R^{- 1} \left(
\norm{\bu}_{L^3 (S(R))}^2
+ \norm{\bb}_{L^3 (S(R))}^2 \right) \\
&\quad + C R^{- 1}
\left(
\norm{\bu}_{L^3 (S(R))}^3
+ \norm{\bu}_{L^3 (S(R))} \norm{\bb}_{L^3 (S(R))}^2 \right) \\
&\quad + C R^{- 6}
\left(1 + \norm{\bu}_{L^3 (S(R))}^6 \right)
\int_{B(R)} |\bw|^2 dx,
\end{split}
\end{equation}
where $C$ depends only on $\mu, \chi, \nu, \gamma$, and $\kappa$ and is independent of $R$.
\end{lemma}

\begin{proof}
We follow the proof of \cite[Proposition 1]{CNY2025}.
Fix $R > 1$, and let $r$ and $s$ satisfy $\sqrt{3} R / 2 \le r < s \le R$.
Choose $\varphi \in C_c^\infty (B(s))$ such that $0 \le \varphi \le 1$, $\varphi = 1$ on $B(r)$ and $(s - r) | \nabla \varphi| + (s - r)^2 |\nabla^2 \varphi| \le C$.
We use the estimates leading to \cite[(22)--(24)]{CNY2025} with the coefficients in \eqref{M11} retained.
The curl term arising from the correction is included in the estimate preceding \cite[(22)]{CNY2025}.
Integrating by parts, we obtain for the two remaining curl terms
\[
2 \chi \int_{B(s)} (\curl \bw) \cdot (\varphi \bu) dx
+ 2 \chi \int_{B(s)} \varphi (\curl \bu) \cdot \bw dx
= 4 \chi \int_{B(s)} \varphi (\curl \bu) \cdot \bw dx
+ 2 \chi \int_{B(s)} \bw \cdot (\nabla \varphi \times \bu) dx.
\]
By Young's inequality, we have $4 \chi |(\curl \bu) \cdot \bw| \le (\chi + \mu / 3) |\curl \bu|^2 + [12 \chi^2 / (\mu + 3 \chi)] |\bw|^2$.
Since $\divg \bu = 0$, we have $\curl \curl \bu = - \Delta \bu$.
Integrating by parts twice, we obtain
\[
\int_{B(s)} \varphi |\curl \bu|^2 dx
\le \int_{B(s)} \varphi |\nabla \bu|^2 dx
+ C \int_{B(s)} |\bu| |\nabla \bu| |\nabla \varphi| dx.
\]
Combining these estimates with the local energy estimates in \cite[pp.~8--10]{CNY2025}, using $B(s) \setminus B(3 s / 4) \subset S(R)$, and absorbing the corresponding terms on the left-hand side, we obtain for every $\ep > 0$
\begin{align*}
\int_{B(r)} \left(\frac{2 \mu}{3} |\nabla \bu|^2 + \nu |\nabla \bb|^2
+ \gamma |\nabla \bw|^2 + \frac{4 \mu \chi}{\mu + 3 \chi} |\bw|^2 \right) dx
&\le 4 \ep \int_{B(s) \setminus B(3 s / 4)}
\left(|\nabla \bu|^2 + |\nabla \bb|^2 + |\nabla \bw|^2 + |\bw|^2 \right) dx \\
&\quad + \frac{C_\ep}{(s - r)^2} \left(\int_{S(R)} (|\bu|^2 + |\bb|^2) dx
+ \int_{B(s)} |\bw|^2 dx \right) \\
&\quad + \frac{C}{s - r} \left(\norm{\bu}_{L^3 (S(R))}^3
+ \norm{\bu}_{L^3 (S(R))} \norm{\bb}_{L^3 (S(R))}^2 \right) \\
&\quad + \frac{C}{s - r} \int_{B(s) \setminus B(r)} |\bu| |\bw|^2 dx,
\end{align*}
where $C$ depends only on $\mu, \chi, \nu, \gamma$, and $\kappa$, and $C_\ep$ may depend on $\ep$.
Choose $\ep = \min \set{2 \mu / 3, \nu, \gamma, 4 \mu \chi / (\mu + 3 \chi)} / 32$ and divide by this minimum.
Using H\"older's inequality, $|S(R)| \le C R^3$, and $(s - r)^{- 1} \le R (s - r)^{- 2}$, we obtain
\begin{equation}
\label{M22}
\begin{split}
\int_{B(r)} \left(|\nabla \bu|^2 + |\nabla \bb|^2 + |\nabla \bw|^2 + |\bw|^2 \right) dx
&\le \frac{1}{8} \int_{B(s)} \left(|\nabla \bu|^2 + |\nabla \bb|^2 + |\nabla \bw|^2 + |\bw|^2 \right) dx \\
&\quad + \frac{C R}{(s - r)^2}
\left(\norm{\bu}_{L^3 (S(R))}^2 + \norm{\bb}_{L^3 (S(R))}^2 \right) \\
&\quad + \frac{C R}{(s - r)^2}
\left(\norm{\bu}_{L^3 (S(R))}^3
+ \norm{\bu}_{L^3 (S(R))} \norm{\bb}_{L^3 (S(R))}^2 \right) \\
&\quad + \frac{C}{(s - r)^2} \int_{B(s)} |\bw|^2 dx
+ \frac{C}{s - r} \int_{B(s) \setminus B(r)} |\bu| |\bw|^2 dx.
\end{split}
\end{equation}
To estimate the last integral on the right-hand side of \eqref{M22}, interpolate between $L^2$ and $L^6$ and apply the Sobolev--Poincar\'e inequality on $B(s)$ to obtain
\[
\norm{\bw}_{L^3 (B(s))}^2
\le C \norm{\bw}_{L^2 (B(s))}
\left(\norm{\nabla \bw}_{L^2 (B(s))}
+ R^{- 1} \norm{\bw}_{L^2 (B(s))} \right),
\]
since $s \ge \sqrt{3} R / 2$.
H\"older's and Young's inequalities, together with $s - r \le R$, yield
\[
\frac{C}{s - r} \int_{B(s) \setminus B(r)} |\bu| |\bw|^2 dx
\le \frac{1}{8} \int_{B(s)} |\nabla \bw|^2 dx
+ \frac{C}{(s - r)^2}
\left(1 + \norm{\bu}_{L^3 (S(R))}^2 \right)
\int_{B(s)} |\bw|^2 dx.
\]
Combining the last term with the quadratic cutoff term in $\bw$ and using
$t \le 1 / 8 + C t^3$ and $(1 + t^2)^3 \le 4 (1 + t^6)$ for $t \ge 0$, we obtain
\[
\frac{C}{(s - r)^2}
\left(1 + \norm{\bu}_{L^3 (S(R))}^2 \right)
\int_{B(s)} |\bw|^2 dx
\le \frac{1}{8} \int_{B(s)} |\bw|^2 dx
+ \frac{C}{(s - r)^6}
\left(1 + \norm{\bu}_{L^3 (S(R))}^6 \right)
\int_{B(R)} |\bw|^2 dx.
\]
Substituting these bounds into \eqref{M22} gives
\begin{align*}
\int_{B(r)} \left(|\nabla \bu|^2 + |\nabla \bb|^2 + |\nabla \bw|^2 + |\bw|^2 \right) dx
&\le \frac{1}{4} \int_{B(s)} \left(|\nabla \bu|^2 + |\nabla \bb|^2 + |\nabla \bw|^2 + |\bw|^2 \right) dx \\
&\quad + \frac{C R}{(s - r)^2}
\left(\norm{\bu}_{L^3 (S(R))}^2 + \norm{\bb}_{L^3 (S(R))}^2 \right) \\
&\quad + \frac{C R}{(s - r)^2}
\left(\norm{\bu}_{L^3 (S(R))}^3
+ \norm{\bu}_{L^3 (S(R))} \norm{\bb}_{L^3 (S(R))}^2 \right) \\
&\quad + \frac{C}{(s - r)^6}
\left(1 + \norm{\bu}_{L^3 (S(R))}^6 \right)
\int_{B(R)} |\bw|^2 dx.
\end{align*}
Applying Lemma \ref{L2} yields the desired result \eqref{M21}. 
\end{proof}

\begin{lemma}
\label{LW}
Let $(\bu, \bb, \bw, \pi)$ be a smooth solution to \eqref{M11}.
Suppose that $\int_{\R^3} |\bu|^{9 / 2} \omega_1 (|\bu|) dx < \infty$ and \eqref{M14} holds.
Then
\begin{equation}
\label{M31}
\sup_{y \in \R^3}
\int_{\set{|x - y| < 1}} |\bw|^2 dx
< \infty,
\qquad
\int_{B(R)} |\bw|^2 dx \le C R^3
\quad \text{for } R \ge 1,
\end{equation}
where $C$ is independent of $R$.
\end{lemma}

\begin{proof}
Since $\omega_1$ is positive and non-decreasing, we have for every $\ep > 0$,
\[
\int_{\set{|\bu| > \ep}} |\bu|^{9 / 2} dx
\le \frac{1}{\omega_1 (\ep)}
\int_{\R^3} |\bu|^{9 / 2} \omega_1 (|\bu|) dx
< \infty.
\]
Hence, $\norm{\bu}_{L^{9 / 2} (\set{|x| > L,\ |\bu| > \ep})} \to 0$ as $L \to \infty$ by the dominated convergence theorem.
Moreover, splitting at $|\bu| = 1$ and applying H\"older's inequality, we obtain for $T \ge 1$,
\begin{equation}
\label{E31a}
\int_{B(T)} |\bu|^2 dx
\le |B(T)|
+ |B(T)|^{5 / 9}
\left(\int_{\set{|\bu| > 1}} |\bu|^{9 / 2} dx \right)^{4 / 9}
\le C T^3 + C T^{5 / 3}
\le C T^3.
\end{equation}

\medskip
\noindent
\textbf{Step 1. Local estimates.}
Let $\psi$ be a Lipschitz function with compact support.
Since $\psi^2 \bw \in H^1 (\R^3)$ has compact support and $\bu$ and $\bw$ are smooth, we can test the third equation in \eqref{M11} with $\psi^2 \bw$ by a density argument.
Integrating by parts and using $\divg \bu = 0$, we get
\begin{align*}
\int_{\R^3} (- \Delta \bw) \cdot \psi^2 \bw dx
&= \int_{\R^3} \nabla \bw : \nabla (\psi^2 \bw) dx
= \int_{\R^3} |\nabla (\psi \bw)|^2 dx
- \int_{\R^3} |\nabla \psi|^2 |\bw|^2 dx, \\
\int_{\R^3} (- \nabla \divg \bw) \cdot \psi^2 \bw dx
&= \int_{\R^3} \divg \bw \divg (\psi^2 \bw) dx
= \int_{\R^3} |\divg (\psi \bw)|^2 dx
- \int_{\R^3} |\bw \cdot \nabla \psi|^2 dx, \\
\int_{\R^3} ((\bu \cdot \nabla) \bw) \cdot \psi^2 \bw dx
&= \frac{1}{2} \int_{\R^3} \psi^2 \bu \cdot \nabla |\bw|^2 dx
= - \int_{\R^3} \psi (\bu \cdot \nabla \psi) |\bw|^2 dx.
\end{align*}
Since $\int_{\R^3} \curl \bu \cdot \psi^2 \bw dx = \int_{\R^3} \bu \cdot \curl (\psi^2 \bw) dx$, we obtain
\begin{equation}
\label{M32}
\begin{split}
&\gamma \int_{\R^3} |\nabla (\psi \bw)|^2 dx
+ \kappa \int_{\R^3} |\divg (\psi \bw)|^2 dx
+ 4 \chi \int_{\R^3} |\psi \bw|^2 dx \\
&= \gamma \int_{\R^3} |\nabla \psi|^2 |\bw|^2 dx
+ \kappa \int_{\R^3} |\bw \cdot \nabla \psi|^2 dx
+ \int_{\R^3} \psi (\bu \cdot \nabla \psi) |\bw|^2 dx
+ 2 \chi \int_{\R^3} \bu \cdot \curl (\psi^2 \bw) dx.
\end{split}
\end{equation}
Using $\curl (\psi^2 \bw) = \psi \curl (\psi \bw) + \nabla \psi \times (\psi \bw)$, $|\curl (\psi \bw)| \le \sqrt{2} |\nabla (\psi \bw)|$, and Young's inequality, we have for every $\ep > 0$,
\begin{equation}
\label{M32a}
2 \chi \left|\int_{\R^3} \bu \cdot \curl (\psi^2 \bw) dx \right|
\le \frac{\gamma}{4} \int_{\R^3} |\nabla (\psi \bw)|^2 dx
+ \ep \int_{\R^3} |\psi \bw|^2 dx
+ C_\ep \int_{\R^3} \left(\psi^2 + |\nabla \psi|^2 \right) |\bu|^2 dx.
\end{equation}

Fix $T \ge 4$ and let $r$ and $s$ satisfy $T - 1 \le r < s \le T$.
Choose $\eta \in C_c^\infty (B(s))$ satisfying $0 \le \eta \le 1$, $\eta = 1$ on $B(r)$, and $|\nabla \eta| \le C / (s - r)$.
We estimate the right-hand side of \eqref{M32} with $\psi = \eta$.
For the first two terms on the right-hand side of \eqref{M32}, we get
\begin{equation}
\label{M32e}
\gamma \int_{\R^3} |\nabla \eta|^2 |\bw|^2 dx
+ \kappa \int_{\R^3} |\bw \cdot \nabla \eta|^2 dx
\le \frac{C (\gamma + \kappa)}{(s - r)^2}
\int_{B(s)} |\bw|^2 dx.
\end{equation}
For the last term on the right-hand side of \eqref{M32}, we take $\ep = 2 \chi$ in \eqref{M32a}.
Since $s - r \le 1$, \eqref{E31a} gives
\begin{equation}
\label{M32da}
2 \chi \left|\int_{\R^3} \bu \cdot \curl (\eta^2 \bw) dx \right|
\le \frac{\gamma}{4} \int_{\R^3} |\nabla (\eta \bw)|^2 dx
+ 2 \chi \int_{\R^3} |\eta \bw|^2 dx
+ \frac{C T^3}{(s - r)^2}.
\end{equation}
For the third term on the right-hand side of \eqref{M32}, we split at $|\bu| = 1$ and use H\"older's inequality to get
\begin{equation}
\label{M32b}
\int_{B(s)} |\bu| |\bw|^2 dx
\le \norm{\bw}_{L^2 (B(s))}^2
+ \norm{\bu}_{L^{9 / 2} (\set{|\bu| > 1})}
\norm{\bw}_{L^{18 / 7} (B(s))}^2.
\end{equation}
Using interpolation and the Sobolev--Poincar\'e inequality
$\norm{\bw}_{L^6 (B(s))} \le C (\norm{\nabla \bw}_{L^2 (B(s))} + s^{- 1} \norm{\bw}_{L^2 (B(s))})$, we obtain
\[
\norm{\bw}_{L^{18 / 7} (B(s))}^2
\le \norm{\bw}_{L^2 (B(s))}^{4 / 3}
\norm{\bw}_{L^6 (B(s))}^{2 / 3}
\le C \norm{\bw}_{L^2 (B(s))}^{4 / 3}
\norm{\nabla \bw}_{L^2 (B(s))}^{2 / 3}
+ C s^{- 2 / 3} \norm{\bw}_{L^2 (B(s))}^2.
\]
By Young's inequality, we have
\[
\frac{C}{s - r}
\norm{\bu}_{L^{9 / 2} (\set{|\bu| > 1})}
\norm{\bw}_{L^2 (B(s))}^{4 / 3}
\norm{\nabla \bw}_{L^2 (B(s))}^{2 / 3} 
\le \min \set{\frac{3 \gamma}{8}, \chi} \norm{\nabla \bw}_{L^2 (B(s))}^2
+ \frac{C}{(s - r)^{3 / 2}}
\norm{\bu}_{L^{9 / 2} (\set{|\bu| > 1})}^{3 / 2}
\norm{\bw}_{L^2 (B(s))}^2.
\]
Since $s \ge 3$ and $0 < s - r \le 1$, it follows that
\begin{equation}
\label{M32c}
\begin{split}
\left|\int_{\R^3} \eta (\bu \cdot \nabla \eta) |\bw|^2 dx \right|
&\le \frac{C}{s - r} \int_{B(s)} |\bu| |\bw|^2 dx \\
&\le \min \set{\frac{3 \gamma}{8}, \chi} \int_{B(s)} |\nabla \bw|^2 dx
+ \frac{C}{(s - r)^2} \int_{B(s)} |\bw|^2 dx.
\end{split}
\end{equation}
We insert \eqref{M32e}, \eqref{M32da}, and \eqref{M32c} into \eqref{M32} and absorb the first two terms on the right-hand side of \eqref{M32da} into the left-hand side.
Since $\kappa \ge 0$ and $\eta = 1$ on $B(r)$, we obtain
\[
\frac{3 \gamma}{4} \int_{B(r)} |\nabla \bw|^2 dx
+ 2 \chi \int_{B(r)} |\bw|^2 dx
\le \min \set{\frac{3 \gamma}{8}, \chi} \int_{B(s)} |\nabla \bw|^2 dx
+ \frac{C}{(s - r)^2}
\left(\int_{B(T)} |\bw|^2 dx + T^3 \right).
\]
Dividing both sides by $\min \set{3 \gamma / 4, 2 \chi}$, we have
\[
\int_{B(r)} \left(|\nabla \bw|^2 + |\bw|^2 \right) dx
\le \frac{1}{2} \int_{B(s)} \left(|\nabla \bw|^2 + |\bw|^2 \right) dx
+ \frac{C}{(s - r)^2}
\left(\int_{B(T)} |\bw|^2 dx + T^3 \right).
\]
Applying Lemma \ref{L2}, we get
\begin{equation}
\label{M33}
\int_{B(T - 1)} \left(|\nabla \bw|^2 + |\bw|^2 \right) dx
\le C \left(\int_{B(T)} |\bw|^2 dx + T^3 \right).
\end{equation}
Using \eqref{M32b} and the above interpolation on $B(T - 1)$, it follows from \eqref{M33} that
\begin{equation}
\label{M33a}
\int_{B(T - 2)} \left(|\bw|^2 + |\bu| |\bw|^2 \right) dx
\le C \left(\int_{B(T)} |\bw|^2 dx + T^3 \right),
\end{equation}
where $C$ is independent of $T$.

\medskip
\noindent
\textbf{Step 2. An estimate with an exponential weight.}
By \eqref{M14}, we can choose $\beta > 0$ and $a > 0$ such that
\[
\liminf_{T \to \infty}
\frac{1}{T}
\log \left(2 + \int_{B(T)} |\bw|^2 dx \right)
< \beta < 2 a
< 4 \sqrt{\frac{\chi}{\gamma + \kappa}}.
\]
Then there exists an increasing sequence $T_j \ge 4$ such that $T_j \to \infty$ and $2 + \int_{B(T_j)} |\bw|^2 dx \le e^{\beta T_j}$.
By the upper bound on $2 a$, we can also fix $\tau > 0$ such that $(1 + \tau) (\gamma + \kappa) a^2 < 4 \chi$.

For $y \in \R^3$ and $R > 1$, define
\[
\psi_{y, R} (x)
= \left(e^{- a \sqrt{1 + |x - y|^2}} - e^{- a R} \right)_+,
\]
where $t_+ = \max \set{t, 0}$.
Then $\psi_{y, R}$ is a Lipschitz function supported in $\set{|x - y| \le \sqrt{R^2 - 1}} \subset \set{|x - y| < R}$.
Moreover, $|\nabla \psi_{y, R}| \le a e^{- a \sqrt{1 + |x - y|^2}}$ almost everywhere, and
$|\nabla \psi_{y, R}| \le a (\psi_{y, R} + e^{- a R})$ on its support.
We estimate the right-hand side of \eqref{M32} with $\psi = \psi_{y, R}$.

For the first two terms on the right-hand side of \eqref{M32}, we use $|\bw \cdot \nabla \psi_{y, R}| \le |\bw| |\nabla \psi_{y, R}|$ and Young's inequality to obtain
\[
\gamma \int_{\R^3} |\nabla \psi_{y, R}|^2 |\bw|^2 dx
+ \kappa \int_{\R^3} |\bw \cdot \nabla \psi_{y, R}|^2 dx
\le (1 + \tau) (\gamma + \kappa) a^2
\int_{\R^3} |\psi_{y, R} \bw|^2 dx
+ C e^{- 2 a R} \int_{\set{|x - y| < R}} |\bw|^2 dx.
\]
For the third term on the right-hand side of \eqref{M32}, Young's inequality yields
$\psi_{y, R} |\nabla \psi_{y, R}|
\le a \psi_{y, R}^2 + a e^{- a R} \psi_{y, R}
\le a (1 + \tau) \psi_{y, R}^2 + (a / (4 \tau)) e^{- 2 a R}$ on the support of $\psi_{y, R}$.
Hence,
\[
\left|\int_{\R^3} \psi_{y, R} (\bu \cdot \nabla \psi_{y, R}) |\bw|^2 dx \right|
\le a (1 + \tau) \int_{\R^3} |\bu| |\psi_{y, R} \bw|^2 dx
+ C e^{- 2 a R}
\int_{\set{|x - y| < R}} |\bu| |\bw|^2 dx.
\]

We next estimate $\int_{\R^3} |\bu| |\psi_{y, R} \bw|^2 dx$.
Let $\ep > 0$ and $L > 0$.
Splitting at $|\bu| = \ep$ and applying H\"older's inequality, we have
\begin{equation}
\label{E1}
\int_{\set{|x| > L}} |\bu| |\psi_{y, R} \bw|^2 dx
\le \ep \norm{\psi_{y, R} \bw}_{L^2 (\R^3)}^2
+ \norm{\bu}_{L^{9 / 2} (\set{|x| > L,\ |\bu| > \ep})}
\norm{\psi_{y, R} \bw}_{L^{18 / 7} (\R^3)}^2.
\end{equation}
Since $\psi_{y, R} \bw \in H^1 (\R^3)$, using interpolation, the Sobolev inequality, and Young's inequality, we obtain
\begin{equation}
\label{E2}
\begin{split}
\norm{\psi_{y, R} \bw}_{L^{18 / 7} (\R^3)}^2
&\le \norm{\psi_{y, R} \bw}_{L^2 (\R^3)}^{4 / 3}
\norm{\psi_{y, R} \bw}_{L^6 (\R^3)}^{2 / 3} \\
&\le C \left(\norm{\nabla (\psi_{y, R} \bw)}_{L^2 (\R^3)}^2
+ \norm{\psi_{y, R} \bw}_{L^2 (\R^3)}^2 \right).
\end{split}
\end{equation}
Combining \eqref{E1} and \eqref{E2}, we get
\begin{equation}
\label{M34}
\int_{\set{|x| > L}} |\bu| |\psi_{y, R} \bw|^2 dx
\le \ep \norm{\psi_{y, R} \bw}_{L^2 (\R^3)}^2
+ C \norm{\bu}_{L^{9 / 2} (\set{|x| > L,\ |\bu| > \ep})}
\left(\norm{\nabla (\psi_{y, R} \bw)}_{L^2 (\R^3)}^2
+ \norm{\psi_{y, R} \bw}_{L^2 (\R^3)}^2 \right).
\end{equation}
We first choose $\ep > 0$ such that
$a (1 + \tau) \ep \le [4 \chi - (1 + \tau) (\gamma + \kappa) a^2] / 8$.
Since $\norm{\bu}_{L^{9 / 2} (\set{|x| > L,\ |\bu| > \ep})} \to 0$ as $L \to \infty$, we can choose $L \ge 1$, independent of $y$ and $R$, such that
\[
C a (1 + \tau)
\norm{\bu}_{L^{9 / 2} (\set{|x| > L,\ |\bu| > \ep})}
\le \min \set{\frac{\gamma}{4},
\frac{4 \chi - (1 + \tau) (\gamma + \kappa) a^2}{8}},
\]
where $C$ is the constant in \eqref{M34}.
Multiplying \eqref{M34} by $a (1 + \tau)$, we obtain
\[
a (1 + \tau) \int_{\set{|x| > L}} |\bu| |\psi_{y, R} \bw|^2 dx
\le \frac{\gamma}{4} \int_{\R^3} |\nabla (\psi_{y, R} \bw)|^2 dx
+ \frac{4 \chi - (1 + \tau) (\gamma + \kappa) a^2}{4}
\int_{\R^3} |\psi_{y, R} \bw|^2 dx.
\]
On $B(L)$, since $0 \le \psi_{y, R} \le 1$ and $\bu$ and $\bw$ are smooth, we have
$\int_{B(L)} |\bu| |\psi_{y, R} \bw|^2 dx \le \int_{B(L)} |\bu| |\bw|^2 dx < \infty$.

For the last term on the right-hand side of \eqref{M32}, we use \eqref{M32a} with $\ep$ replaced by
$[4 \chi - (1 + \tau) (\gamma + \kappa) a^2] / 4$.
Note that $\psi_{y, R}^2 + |\nabla \psi_{y, R}|^2 \le (1 + a^2) e^{- 2 a \sqrt{1 + |x - y|^2}}$ almost everywhere.
As in \eqref{E31a}, we have
\[
\int_{\R^3} e^{- 2 a \sqrt{1 + |x - y|^2}} |\bu|^2 dx
\le \int_{\R^3} e^{- 2 a \sqrt{1 + |x - y|^2}} dx
+ \left(\int_{\set{|\bu| > 1}} |\bu|^{9 / 2} dx \right)^{4 / 9}
\left(\int_{\R^3} e^{- (18 a / 5) \sqrt{1 + |x - y|^2}} dx \right)^{5 / 9}
\le C.
\]
Here, the exponential integrals are finite since $a > 0$, and they do not depend on $y$ by a change of variables.
Inserting these estimates into \eqref{M32} and absorbing the terms containing $\psi_{y, R} \bw$ into the left-hand side, we obtain
\[
\frac{\gamma}{2} \int_{\R^3} |\nabla (\psi_{y, R} \bw)|^2 dx
+ \frac{4 \chi - (1 + \tau) (\gamma + \kappa) a^2}{2}
\int_{\R^3} |\psi_{y, R} \bw|^2 dx
\le C + C e^{- 2 a R} \int_{\set{|x - y| < R}}
\left(|\bw|^2 + |\bu| |\bw|^2 \right) dx.
\]
In particular,
\begin{equation}
\label{M35}
\int_{\R^3} |\psi_{y, R} \bw|^2 dx
\le C + C e^{- 2 a R}
\int_{\set{|x - y| < R}}
\left(|\bw|^2 + |\bu| |\bw|^2 \right) dx,
\end{equation}
where $C$ is independent of $y$ and $R$.

\medskip
\noindent
\textbf{Step 3. Removal of the cutoff and the uniform local bound.}
Fix $y \in \R^3$ and take $R = T_j - |y| - 2 > 1$ for sufficiently large $j$.
If $|x - y| < R$, then $|x| < T_j - 2$.
Applying \eqref{M33a} with $T = T_j$ to the last term in \eqref{M35} and using $\int_{B(T_j)} |\bw|^2 dx \le e^{\beta T_j}$, we obtain
\begin{align*}
\int_{\R^3} |\psi_{y, R} \bw|^2 dx
&\le C + C e^{- 2 a (T_j - |y| - 2)}
\left(\int_{B(T_j)} |\bw|^2 dx + T_j^3 \right) \\
&\le C + C e^{2 a (|y| + 2)}
\left(e^{- (2 a - \beta) T_j} + T_j^3 e^{- 2 a T_j} \right).
\end{align*}
Since $2a > \beta > 0$, the last term tends to zero as $j \to \infty$.
Moreover, $\psi_{y, R}$ increases to $e^{- a \sqrt{1 + |x - y|^2}}$ as $j \to \infty$.
Hence, by the monotone convergence theorem, we have
\begin{align*}
e^{- 2 a \sqrt{2}} \int_{\set{|x - y| < 1}} |\bw|^2 dx
&\le \int_{\R^3} e^{- 2 a \sqrt{1 + |x - y|^2}} |\bw|^2 dx \\
&= \lim_{j \to \infty} \int_{\R^3} |\psi_{y, T_j - |y| - 2} \bw|^2 dx
\le C.
\end{align*}
Since $C$ is independent of $y$, taking the supremum over $y \in \R^3$ yields the first result in \eqref{M31}.
For $R \ge 1$, the ball $B(R)$ is covered by at most $C R^3$ balls of radius $1$.
Summing the first result in \eqref{M31} over these balls yields the second result.
\end{proof}

\section{Proof of Theorem \ref{TM}}
\label{S6}

Lemma \ref{LW}, with \eqref{M13} and \eqref{M14}, yields $\int_{B(R)} |\bw|^2 dx \le C R^3$ for $R \ge 1$.
The dyadic selection leading to \eqref{H36} and the estimates \eqref{H32}, \eqref{H33}, and \eqref{H34} use only \eqref{H12} and \eqref{H13}.
Thus, the same argument applies under \eqref{M12b} and \eqref{M13}.
Along the resulting sequence $R = 2^{n_j} \to \infty$, the first two terms on the right of \eqref{M21} tend to zero.
In particular, \eqref{H33} and \eqref{H36} give
$\norm{\bu}_{L^3 (S(R))}^3 = o(R)$ along this sequence.
For all sufficiently large $j$, the last term in \eqref{M21} is therefore bounded by
\[
\frac{C}{R^6}
\left(1 + \norm{\bu}_{L^3 (S(R))}^6 \right)
\int_{B(R)} |\bw|^2 dx
\le C (R^{- 3} + R^{- 1})
\to 0.
\]
Applying \eqref{M21} and then fixing any $\rho > 0$, we conclude that
\[
\int_{B(\rho)}
\left(|\nabla \bu|^2 + |\nabla \bb|^2 + |\nabla \bw|^2 + |\bw|^2 \right) dx
= 0.
\]
Hence $\bu$ and $\bb$ are constant and $\bw \equiv 0$.
The positivity of the weights and \eqref{M13} then give $\bu \equiv 0$ and $\bb \equiv 0$.
\qed

\section*{Declarations}

\textbf{Conflict of interest}
The authors declare that there is no conflict of interest regarding the publication of this article.

\textbf{Ethics approval}
The work does not involve the study of live subjects.
Ethical approval is not needed for the study.

\textbf{Funding}
Youseung Cho was supported by the National Research Foundation of Korea(NRF) grant funded by the Korea government(MSIT) (RS-2024-00442483).
Hyunjin In was supported by the National Research Foundation of Korea(NRF) grant funded by the Korea government(MSIT) (RS-2024-00360798 and RS-2026-25566720) and Basic Science Research Program through the  National Research Foundation of Korea(NRF) funded by the Ministry of Education(RS-2021-NR060141).
G. Vergara-Hermosilla was supported by the Research Institute for Mathematical Sciences, an International Joint Usage/Research Center located in Kyoto University, Japan.

\textbf{Data availability} 
Data sharing is not applicable to this article as no datasets were generated or analysed during the current study.

\end{document}